\documentclass{amsart}
\usepackage{amsmath, amsthm, amssymb}
\usepackage{amsfonts}
\usepackage[thmtools-compat]{keytheorems}
\usepackage{hyperref}
\usepackage{zref-clever}
\usepackage{enumitem}

\NewCommandCopy{\cref}{\zcref}
\NewDocumentCommand{\Cref}{m}{\zcref[S]{#1}}

\theoremstyle{definition}
\declaretheorem[style=definition, name=Theorem, numberwithin=section]{thm}
\declaretheorem[style=definition, name=Proposition, sibling=thm]{prop}
\declaretheorem[style=definition, name=Definition, sibling=thm]{defn}
\declaretheorem[style=definition, name=Lemma, sibling=thm]{lemma}
\declaretheorem[style=definition, name=Example, sibling=thm]{ex}

\newcommand{\lat}{\mathcal{L}}
\newcommand{\bs}{\mathcal{G}}
\newcommand{\mc}{\mathcal{M}}
\newcommand{\chow}{\operatorname{CH}}
\newcommand{\ka}{\mathcal{K}_A}
\newcommand{\kbs}{\Sigma_{M, \bs}}
\newcommand{\join}{\vee}
\newcommand{\meet}{\wedge}
\newcommand{\hilb}{H}
\newcommand{\RR}{\mathbb{R}}
\newcommand{\ord}{\triangleleft}
\newcommand{\abs}[1]{\left\lvert  #1 \right\rvert}
\newcommand{\floor}[1]{\left\lfloor  #1 \right\rfloor}
\newcommand{\cN}{n}

\renewcommand{\bot}{\hat{0}}
\renewcommand{\top}{\hat{1}}
\newcommand{\nested}{\mathcal S}
\newcommand{\TT}{\mathcal T}
\newcommand{\comp}{\hat}

\DeclareMathOperator{\fac}{Fact}
\DeclareMathOperator{\des}{Des}
\DeclareMathOperator{\tr}{Tr}
\DeclareMathOperator{\rk}{rk}
\DeclareMathOperator{\cl}{cl}
\DeclareMathOperator{\fy}{FY}

\title{Matroid Chow Polynomials and Constructible Building Sets}
\author{Edward Xiong}

\begin{document}

\begin{abstract}
    We say a building set of a matroid is constructible if every nonatomic flat in the building set is the join of two smaller members. This condition generalizes many other classes of building sets, and necessarily holds when the associated Chow ring is Koszul. We prove the Chow polynomial of a constructible building set is $\gamma$-positive, and that its coefficients and first differences are $f$-vectors of simplicial complexes. We extend a formula for the Chow polynomial of complete building sets of Coron, Ferroni, and Li to work for arbitrary building sets.
\end{abstract}

\maketitle

\tableofcontents

\section{Introduction}

For a simple matroid $M$ and a building set $\bs$ on its lattice of flats, Feichtner and Yuzvinsky associate a graded algebra $\chow(M, \bs)$ to the built matroid $(M, \bs)$ \cite{fy}. This is known as the Chow ring of the built matroid $(M, \bs)$, and generalizes the Chow ring of the wonderful compactifications introduced by De Concini and Procesi \cite{deconcini}.

For the maximal building set on a given matroid $M$, this construction gives the Chow ring of Adiprasito, Huh, and Katz, who use the Hodge-Riemann relations of the Chow ring to prove log-concavity of the coefficients of the characteristic polynomial \cite{ahk}. Pagaria and Pezzoli prove the K\"ahler package on the more general setting of polymatroids equipped with building sets \cite{pp}. In particular, Poincar\'e duality and the hard Lefschetz property imply that the Hilbert series
\[
    \hilb(M, \bs)(t) = \sum_{i \geq 0} \dim \chow^i(M,\bs) t^i
\]
of the Chow ring $\chow(M, \bs)$, often called the Chow polynomial, is palindromic and unimodal.

For maximal building sets, the Chow polynomial is conjectured to be real-rooted \cite{stevens, fs}. Br\"and\'en and Vecchi prove the conjecture on uniform matroids \cite{bv}. Recent progress has also been made on the weaker property of $\gamma$-positivity. For a palindromic polynomial $h(t)$ with degree $d$, it is $\gamma$-positive if every coefficient $\gamma_i$ in the expansion
\[
    h(t) = \sum_{i=0}^{\floor{d/2}} \gamma_i t^i (1+t)^{d-2i},
\]
is nonnegative. A real-rooted palindromic polynomial with non-negative coefficients is necessarily $\gamma$-positive. Ferroni, Matherne, Stevens, and Vecchi proved $\gamma$-positivity of the Chow polynomial for maximal building sets \cite{fmsv}. They also prove $\gamma$-positivity of the augmented Chow polynomial introduced by Braden, Huh, Matherne, Proudfoot, and Wang, which can be realized as the Chow polynomial of a free coextension equipped with a distinguished building set \cite{semismall}. Stump also obtains $\gamma$-positivity of the Chow and augmented Chow polynomials by a combinatorial expansion \cite{stump}. Coron, Ferroni, and Li extend $\gamma$-positivity to flag and complete building sets and give a combinatorial formula for the $\gamma$-expansion \cite{cfl2}. Both classes contain the maximal building set, and complete building sets also include augmented Chow rings. They also conjecture that the Chow rings of flag and complete building sets are Koszul. Mastroeni and McCullough prove Koszulity for Chow rings of maximal building sets and augmented Chow rings in \cite{mm}, and Coron proves Koszulity for supersolvable built lattices in \cite{supersolvable}. These cases are all contained in the class of complete built matroids. For arbitrary building sets, $\gamma$-positivity can fail \cite{efjmpv}.

\subsection{Constructible building sets}

We say a built matroid $(M, \bs)$ is constructible if every nonatomic flat $G \in \bs$ can be written as a join $G = F_1 \join F_2$ for $F_1, F_2 \in \bs$ strictly below $G$. This condition generalizes both the complete and flag building sets of \cite{cfl2}. If the Chow ring of a building set is quadratic, it is necessarily realized by a constructible built matroid, also implying that Koszul Chow rings are constructible. We establish the $\gamma$-positivity of constructible built matroids:
\begin{restatable}{thm}{gammapositive}\label{thm:gamma-positive}
    If $(M, \bs)$ is constructible, then the Chow polynomial $\hilb(M,\bs)$ is $\gamma$-positive.
\end{restatable}
In particular, this implies that if the Chow ring of a built matroid is Koszul, the Chow polynomial is $\gamma$-positive. This resolves the question of \cite[Question 6.4(i)]{efjmpv}. Coron, Ferroni, and Li discuss the broader question in \cite[Section 9.1]{cfl2}.

The proof of \Cref{thm:gamma-positive} uses the simplicial generators $\{h_G\}_{G \in \bs}$ initially defined for maximal building sets in \cite{bes} and generalized to built polymatroids in \cite{pp}. Pagaria and Pezzoli prove that these simplicial generators lie on the closure of a cone satisfying the K\"ahler package. For a building set element $G = F_1 \join F_2$ as in the definition of constructibility, the simplicial generators also satisfy the quadratic relations
\[
    (h_G - h_{F_1})(h_G - h_{F_2}) = 0.
\]
Then the action of the simplicial generators splits the Chow polynomial into the sum of the Hilbert series of smaller Lefschetz modules satisfying the K\"ahler package about the same cone, giving an induction of the degree of the Chow ring.

The above relations also yield a squarefree set of standard monomials of the Chow ring, implying that the coefficients of the Chow polynomial form the $f$-vector of a simplicial complex. By the hard Lefschetz property, the first differences of the coefficients also form an $f$-vector.
\begin{restatable}{thm}{fvector}\label{thm:f-vector}
    Let $(M, \bs)$ be a constructible building set with Chow polynomial $\hilb(\chow(M, \bs)) = \sum_{i = 0}^d h_i t^i$. Then
    \begin{enumerate}[label=(\arabic*)]
        \item The vector $(h_0, \dots, h_d)$ is the $f$-vector of a simplicial complex.
        \item The vector $(h_0, h_1 - h_0, \dots, h_{\lfloor d/2\rfloor} - h_{\lfloor d/2 \rfloor - 1})$ is an $f$-vector.
    \end{enumerate}
\end{restatable}
For the complete case, Coron, Ferroni, and Li obtain a pure $f$-vector realization \cite[Corollary 8.7]{cfl2}.

\subsection{A formula for arbitrary building sets}

In \cite{fy}, Feichtner and Yuzvinsky provide a monomial basis for the Chow ring $\chow(M, \bs)$, which gives the Chow polynomial as a sum over nested sets. For arbitrary building sets on polymatroids, Eur, Ferroni, Matherne, Pagaria, and Vecchi provide recursive and explicit formulas for the Chow polynomial derived from the characteristic polynomials of the intervals on the incidence algebra of the polymatroid \cite{efjmpv}. In \cite{cfl2}, Coron, Ferroni, and Li obtain a combinatorial formula for the $\gamma$-expansion of the Chow polynomial for complete building sets by grouping the monomials of the FY basis by \textit{stable maximal nested sets}, then showing that the descent statistic of \cite{cfl1} on the stable maximal nested sets corresponds to a single term in the $\gamma$-polynomial. This formula generalizes results in \cite{stump} and \cite{fmv}.

We extend the formula of \cite{cfl2} to arbitrary building sets. A maximal nested set is a rooted forest under the inclusion order on flats. At a flat $G$, the join $J^G$ of all its children is covered by $G$, and the label of $G$ is the smallest atom in $G \setminus J^G$. We say a flat is a \textit{descent} if its label is larger than the label of its parent. A maximal nested set $\TT$ is \textit{stable} if every descent has a child which is not a descent. Let $\cN^{\text{stable}}(M, \bs)$ be the set of stable maximal nested sets, $\des(\TT)$ be the set of descents of $\TT$, and define
\[
    n_{\TT}(F) = \abs{\{ C \colon C \text{ is a child of } F, C \notin \des(\TT)\}} + \mathbf{1}_{F \notin \des(\TT)}.
\]
Let $[m] = 1 + t + \dots + t^{m-1}$.

\begin{restatable}{thm}{chowformula}\label{thm:chowformula}
    For an arbitrary built matroid $(M, \bs)$ and any order on the atoms, the Chow polynomial $\hilb(M, \bs)$ is equal to
    \[
        \hilb(M, \bs) = \sum_{\TT \in \cN^{\text{stable}}(M, \bs)} t^{\abs{\des(\TT)}}\prod_{F \in \TT} [n_\TT(F)].
    \]
\end{restatable}

In this sum, each term is palindromic and unimodal about degree $d/2$, providing a combinatorial proof of these properties for all building sets. In the complete case with a corresponding atom order, the $n_\TT(F)$ are all equal to 1 or 2, recovering the descent statistic of \cite{cfl2} for complete building sets.

\subsection*{Acknowledgements}

This work was done under the UROP+ program of the mathematics department at MIT, with mentor Son Nguyen. I thank Ethan Partida for helpful discussions and for suggesting the connection to Koszulity.

\section{Background}

In this section we review results on building sets, nested set complexes, and Chow rings which are necessary to prove our main results. We refer to \cite{oxley} for background on matroids. Throughout this paper, we assume all matroids are simple. 

\subsection{Building sets}

For a matroid $M$ on ground set $E$, let $\lat(M)$ be the geometric lattice of flats of $M$, with partial order $<$. We denote the bottom and top of $\lat(M)$ as $\bot = \emptyset$ and $\top = E$, respectively. For a subset $\bs \subseteq \lat(M) \setminus \bot$ and for any flat $F \in \lat(M) \setminus \bot$, define $\fac(F)$, called the factors of $F$, to be the set of maximal elements in $\{ G \in \bs \colon G \leq F \}$. Note that if $F \in \bs$, $\fac(F) = \{ F \}$. We identify certain subsets $\bs$ as building sets, originally introduced in \cite{fk}:

\begin{defn}
    On a matroid $M$, A subset $\bs \subseteq \lat(M) \setminus \bot$ of the flats of $M$ is a building set if for every nonzero flat $F \in \lat(M) \setminus \bot$, there exists the isomorphism
    \[
        \psi_F \colon \prod_{G \in \fac(F)} [\bot, G] \xrightarrow{\cong} [\bot,F]
    \]
    given by
    \[
        \psi_F((H_G)_{G \in \fac(F)}) = \bigvee_{G \in \fac(F)} H_G.
    \]
    The map $\psi_F$ is known as the \textit{structural isomorphism} at $F$.
\end{defn}

The minimal building set $\bs_{\text{min}}$ consists of the set of nonzero flats $F$ such that the interval $[\bot, F]$ is indecomposable, meaning the interval cannot be written as a nontrivial direct product of smaller posets. The maximal building set $\bs_{\text{max}}$ consists of all nonzero flats $\bs_{\text{max}} = \lat(M) \setminus \bot$. In particular, every building set contains all the atoms of $\lat(M)$. Backman and Danner show that the inclusion order on building sets forms a supersolvable convex geometry \cite{bd}. A built matroid is \textit{irreducible} if $\top \in \bs$.

We also have the equivalent characterization of building sets:

\begin{prop}[{\cite[Proposition 2.11]{bd}}]
    A subset $\bs \subseteq \lat(M) \setminus \bot$ is a building set if $\bs_{\text{min}} \subseteq \bs$, and for all $F_1, F_2 \in \bs$ such that $F_1 \meet F_2 \neq 0$, $F_1 \join F_2 \in \bs$.
\end{prop}

If $\bs$ is a building set of a matroid $M$, we call $(M,\bs)$ a built matroid. We say that $(M,\bs)$ is irreducible if $\top \in \bs$, and reducible otherwise. We extend standard operations on matroids to building sets as follows: on a flat $F \in \lat(M)$, define
\[
    \bs^F = \{G \in \bs \colon G \leq F \}, \qquad \bs_F = \{F \join G \colon G \in \bs \} \setminus \{ F \}.
\]
Then $\bs^F$ is a building set on the matroid restriction $M^F$, which has lattice of flats $[\bot, F]$. Similarly, $\bs_F$ is a building set on the contraction $M_F$ with lattice of flats $[F, \top]$. We use $\bs_F^G$ to denote the building set on the lattice $[F, G]$. The deletion of an atom $\bs \setminus e$ is the building set
\[
    \bs \setminus e = \{ S \in \lat(M \setminus e ) \colon \cl_M(S) \in \bs\}
\]
on the matroid $M \setminus e$. Recall that the modular cut of \cite{crapo} is an upward-closed collection of flats which is closed under taking the meet of any modular pair. Let $\mc$ be an atom-free modular cut. On the single-element extension $M \cup_{\mc} e$, we can define the building set
\[
    \bs\cup_{\mc}e =\{\cl_{M\cup_{\mc}e}(G)\colon G\in\bs\} \sqcup\{\{e\}\}.
\]
On the truncation $\tr_\mc M$ we can define the building set
\[
    \tr_\mc \bs = \bs\cap\lat(\tr_{\mc}M).
\]
This is equivalent to the building set obtained by contracting the single-element extension of $(M, \bs)$ by the added atom $e$. These operations are discussed in \cite{bdf, cfl2}.

\subsection{Nested sets}

On a built matroid $(M, \bs)$, a subset $\nested \subseteq \bs$ is nested if for all antichains $\mathcal{A} \subseteq \nested$ with size at least 2,
\[
    \bigvee_{G \in \mathcal{A}} G \notin \bs.
\]

The nested sets of a building set $\bs$ form an abstract simplicial complex with vertex set $\bs$, which we denote as the nested set complex $\cN(M, \bs)$. Feichtner and Sturmfels relate these complexes to subdivision of Bergman complexes in \cite{nested-bergman}. More recently, Coron, Ferroni, and Li prove that the nested set complex is vertex decomposable and shellable, and Backman, Dorpalen-Barry, Nathanson, Partida, and Prime give a line shelling of the complex \cite{cfl1, lineshellings}. We present the most important properties of the nested set complex for our arguments.

\begin{lemma}[{\cite[Proposition 2.8]{fk}} and {\cite[Lemma 2.19]{cfl1}}]\label{lemma:tree}
    If $\mathcal{A}$ is a nonempty antichain in a nested set, then $\fac(\bigvee \mathcal{A}) = \mathcal{A}$. In particular, a nested set is a rooted forest under inclusion.
\end{lemma}

\begin{proof}
    Let $X = \bigvee \mathcal{A}$. Then each element of $\mathcal{A}$ lies below a unique factor $G \in \fac(X)$. By the structural isomorphism at $X$, the join of all such elements beneath $G$ is $G$. If there are at least two such elements, this would be an antichain with join in $\bs$. Therefore $G \in \mathcal{A}$, and $\mathcal{A}$ is given by $\fac(X)$. Thus for any two incomparable flats $F_1$ and $F_2$ in the nested set, the factors of $F_1 \join F_2$ are $F_1$ and $F_2$ and $F_1 \meet F_2 = \bot$. This implies that any flat in the nested set has a unique parent when one exists.
\end{proof}

For any flat $G \in \nested$, we can also define the local interval of $\nested$ at $G$ to be
\[
    L^G(\nested) = (M, \bs)_{J^G}^G
\]
where $J^G < G$ is defined as $J^G = \bigvee \nested_{<G}$. We have the following facts relating the link of the nested set complex at some $\nested$ with its local intervals:

\begin{prop}[{\cite{cfl2, cfl1}}]\label{prop:nested-construction}
    Let $(M, \bs)$ be an irreducible built matroid.
    \begin{enumerate}[label=(\roman*)]
        \item For any $F \in \lat(M) \setminus \top$ and $G \in \bs_F$, the element $G$ has a unique factor in $\bs$ which is not a factor of $F$, denoted $G / F$.
        \item For any nested set $\nested \in \cN(M, \bs)$ and any collection of nested sets $(\nested_G)_{G \in \nested \cup \top}$ with $\nested_G \in \cN(L^G(\nested))$ for every $G \in \nested \cup \top$, the collection
              \[
                  \nested \circ (\nested_G)_G = \nested \cup \bigcup_{G \in \nested \cup \top} \{H / J^G \colon H \in \nested_G\}
              \]
              is a nested set of $(M, \bs)$.
        \item For any $G \in \nested \cup \top$ and any $G' \in \nested_G$, we have an isomorphism of built lattices
              \[
                  L^{G' / J^G}(\nested \circ (\nested_G)_G) \simeq L^{G'}(\nested_G),
              \]
              which is given by taking the join with all the factors of $G'$ which are not below $G' / J^G$.
        \item For any nested set $\nested \in \cN(M, \bs)$, the map $\nested \circ$ establishes a bijection between the collections of nested sets $(\nested_G)_{G \in \nested \cup \top}$ where $\nested_G \in \cN(L^G(\nested))$ for any $G \in \nested \cup \top$, and the nested sets of $(M, \bs)$ containing $\nested$.
    \end{enumerate}
\end{prop}

\begin{lemma}[{\cite[Lemma 2.27]{cfl1}}]\label{lemma:maximal-nested-1}
    For a built matroid $(M, \bs)$, a nested set $\nested \in \cN(M, \bs)$ is maximal if and only if all its local intervals $L^G(\nested)$ for $G \in \nested$ have rank 1. All maximal nested sets have cardinality $\rk(M)$.
\end{lemma}

\begin{proof}
    By \Cref{prop:nested-construction}(iv), the collection of nested sets containing $\nested$ is trivial exactly when all the local intervals $L^G(\nested)$ are trivial, which is equivalent to the local interval being rank 1. For any $G \in \nested$, let $F_1, \dots, F_k$ be the maximal flats in $\nested$ less than $G$. By \Cref{lemma:tree}, the $F_i$ are the factors of $J^G$. Therefore $\rk(J^G) = \sum_{i = 1}^k \rk(F_i)$. If $\nested$ is maximal, $\rk(G) - \rk(J^G) = 1$ for all $G \in \nested$. All nonmaximal flats appear once as the child of another flat, so summing $\rk(G) - \rk(J^G) = 1$ over all $G \in \nested$ implies that $\abs{\nested} = \sum_{G \in \fac(\top)} \rk(G) = \rk(M)$ by the structural isomorphism.
\end{proof}

\subsection{Chow rings}

For each built matroid $(M, \bs)$ we can associate a Chow ring and a corresponding Chow polynomial. Following \cite{fy}, we have the following construction of the Chow ring:

\begin{defn}
    For a built matroid $(M, \bs)$, the Chow ring $\chow(M, \bs)$ is defined as the graded algebra $\chow(M, \bs) = \RR[x_G \colon G \in \bs] / I$, where $I$ is the ideal generated by the relations
    \[
        \prod_{i = 1}^m x_{G_i} \quad \text{for} \quad \{G_1, G_2, \dots, G_m\} \notin \cN(M, \bs)
    \]
    and
    \[
        \sum_{G \geq F} x_G \quad \text{for} \quad F \text{ an atom of $\lat(M)$}.
    \]
    We call these relations the FY relations.
\end{defn}

Note that $I$ is a homogeneous ideal. Thus $\chow(M, \bs)$ decomposes into its graded pieces $\chow^i(M, \bs)$, where each $\chow^i(M, \bs)$ is a vector space over $\RR$. The Hilbert series of the Chow ring is given by
\[
    \hilb(\chow(M, \bs)) = \sum_{i = 0}^{\rk(M) - 1} \dim (\chow^i(M, \bs)) t^i.
\]
This is known as the Chow polynomial of $(M, \bs)$. For ease of notation, we also write $\hilb(M,\bs)$ to be the Chow polynomial. Feichtner and Yuzvinsky also present a basis of the algebra with the following monomials, which we call the FY-monomials:
\begin{defn}
    The FY monomials $\fy(M, \bs)$ are the set of all monomials
    \[
        x_{\nested}^\alpha = x_{F_1}^{\alpha_1} x_{F_2}^{\alpha_2} \dots x_{F_k}^{\alpha_k}
    \]
    where $\nested = \{F_1, \dots, F_k\}$ is a nested set of $\bs$ and each $\alpha_i$ satisfies $0 < \alpha_i < \rk(F_i) - \rk(J^{F_i})$. These monomials form a basis of $\chow$ as a vector space, giving the formula
    \[
        \hilb(M, \bs) = \sum_{m \in \fy(M, \bs)} t^{\deg(m)}.
    \]
\end{defn}

In particular, note that the empty set contributes 1 to the Chow polynomial. If $\bs$ is irreducible, then $x_{\top}^{\rk(M) - 1}$ contributes $t^{\rk(M) - 1}$ to the Chow polynomial, and the degree of $\hilb(M,\bs)$ is thus $\rk(M) - 1$.

Consider a building set $\bs$ with maximal elements $\fac(\top)$. Any antichain meeting multiple factors has join outside of $\bs$, so a set of flats of $\bs$ is nested if and only if the subset beneath each element of $\fac(\top)$ is nested. Also each atom of $M$ lies beneath a unique factor in $\fac(\top)$. Thus the Chow ring can be decomposed as the tensor product
\[
    \chow(M, \bs) = \bigotimes_{X \in \fac(\top)} \chow(M^X, \bs^X)
\]
and the Chow polynomial becomes
\[
    \hilb(M,\bs) = \prod_{X \in \fac(\top)} \hilb(M^X, \bs^X),
\]
where each $(M^X,\bs^X)$ is an irreducible built matroid by construction. The degree $d$ of an arbitrary Chow polynomial is therefore
\[
    \deg \hilb(M,\bs) = \rk(M) - \abs{\fac(\top)}.
\]

\section{Chow Rings of Constructible Building Sets}

In this section, we define the class of constructible building sets and prove \Cref{thm:gamma-positive}. The Chow ring satisfies the K\"ahler package with respect to a cone given by a set of simplicial generators satisfying some quadratic relations, and we use the descent lemma to induct on all Lefschetz modules over this cone to obtain $\gamma$-positivity. This unifies positivity results on the flag and complete classes of \cite{cfl2}, as well as implying $\gamma$-positivity of Koszul Chow rings. We also use the same relations on the simplicial generators to prove \Cref{thm:f-vector}.

\subsection{Constructible building sets}

We say a built matroid $(M, \bs)$ is \textit{constructible} if for all non-atomic flats $G \in \bs$, there exist two strictly smaller flats $F_1, F_2 \in \bs$ such that $F_1 \join F_2 = G$. We observe that constructibility is preserved by the built matroid operations of restriction, contraction, extensions, and truncations.

\begin{prop}
    If $(M, \bs)$ is constructible, the restriction $(M^F, \bs^F)$ and contraction $(M_F, \bs_F)$ are constructible. Given a $\bs$-compatible modular cut $\mc$, the single-element extension $(M \cup_\mc e, \bs \cup_\mc e)$ and the truncation $\tr_\mc(M, \bs)$ are also constructible.
\end{prop}

\begin{proof}
    If $H \in \bs^F$ is non-atomic and $H = G_1 \join G_2$, then $G_1, G_2 \leq H \leq F$, so both flats lie in $\bs^F$. Consider the contraction at a flat $F$, and let $H\in\bs_F$ be non-atomic in the interval $[F, \top]$. Choose $G \in \bs$ of minimal rank such that $F \join G = H$. The flat $G$ is non-atomic, and write $G = G_1 \join G_2$ with distinct $G_1, G_2 < G$ in $\bs$. Then
    \[
        H = (F \join G_1) \join ( F \join G_2).
    \]
    Minimality of $G$ implies that each $F \join G_i$ is different from both $F$ and $H$. They are also distinct, since otherwise their join would be strictly below $H$. Thus contractions preserve constructibility.

    Let $(M, \bs) \cup_{\mc} e$ be a single-element extension along a $\bs$-compatible modular cut. Every nonatomic member of the extended building set has the form $H=\cl_{M \cup_{\mc} e}(G)$ for some nonatomic $G \in \bs$. Choose $G_1, G_2 < G$ in $\bs$ with $G = G_1 \join G_2$. We have
    \[
        H = \cl_{M \cup_{\mc} e}(G_1) \join \cl_{M \cup_{\mc} e}(G_2).
    \]
    Each term is less than $H$, and the two flats are necessarily distinct. Thus $\bs$-compatible single-element extensions preserve constructibility. A truncation is equivalent to a single-element extension followed by a contraction on the added atom, so they also preserve constructibility.
\end{proof}

\begin{ex}
    Consider the uniform matroid $M = U_{3,4}$ with ground set $E = \{1,2,3,4\}$ and building set $\bs$ containing the atoms, 14, and $E = 1234$. We have $14 = 1 \join 4$ and $E = 14 \join 2$, so $\bs$ is constructible. The deletion of 4 yields the Boolean matroid $M \setminus 4 = B_3$ with building set
    \[
        \bs \setminus 4 = \{1,2,3, 123\}
    \]
    which is not constructible.
\end{ex}

Thus deletion can fail to preserve constructibility. Constructible building sets encompass a large number of previously studied classes of building sets, in particular including the complete and flag building sets of Coron, Ferroni, and Li defined in \cite{cfl2}. A building set $\bs$ is flag if, for any antichain $\mathcal{A} \subset \bs$ with at least 2 elements such that $\bigvee_{G \in \mathcal A} G \in \bs$, then there exist two distinct $G, G' \in \mathcal{A}$ such that $G \join G' \in \bs$. Equivalently, the nested set complex $\cN(M, \bs)$ is a flag simplicial complex, meaning that every minimal non-face has size 2. A built matroid $(M, \bs)$ is complete if there exists a total order $\ord$ on the atoms of $M$ such that for every $G \in \bs$, when we write the atoms of $G$ according to the given order $G = \{e_1 \ord e_2 \ord \dots \ord e_k \}$, then the chain of flats
\[
    F_i = \cl_M(\{e_1, e_2, \dots, e_i\})
\]
is contained in $\bs$ for $1 \leq i \leq k$.

\begin{prop}
    Flag building sets and complete building sets are constructible.
\end{prop}

\begin{proof}
    Let $\bs$ be a building set. If $\bs$ is flag, let $G \in \bs$ be a non-atomic building-set element and consider the set $\mathcal{A}$ of maximal building-set elements strictly less than $G$. The flats of $\mathcal{A}$ necessarily contain all the atoms of $G$ and are an antichain by construction, so they join to $G$. By flagness, there must be two distinct elements in $\mathcal{A}$ which join to a flat in $\bs$, which is necessarily $G$ since the elements of $\mathcal{A}$ were taken to be maximal.

    For the complete case, for any non-atomic $G \in \bs$ the chain of elements $F_i \in \bs$ as in the definition are all building-set elements. Since adjoining an atom increases the rank of a flat by at most 1, and $F_k = \cl_M(\{e_1,\dots, e_k\}) = G$, there exists some $F_i$ with rank $\rk(G) - 1$. Also $F_i < G$, so adjoining some atom $a$ yields $G = F_i \join a$.
\end{proof}

\begin{ex}\label{ex:constructible}
    Consider the uniform matroid $M = U_{4,5}$ with ground set $E = \{1,2,3,4,5\}$ and building set $\bs$ containing the atoms and the flats
    \[
        12, \quad 34, \quad 123, \quad 134, \quad E.
    \]
    This is indeed a valid building set. We have $1 \join 2 = 12, 3 \join 4 = 34, 12 \join 3 = 123, 34 \join 1 = 134$, and $123 \join 4 = E$ so $\bs$ is constructible. However, $\bs$ is not flag or complete: the set $\{12, 4, 5 \}$ is an antichain in $\bs$ with join $E \in \bs$, but the join of any two elements is not contained in $\bs$. Thus $\bs$ is not flag. Completeness on the flat 123 requires that there exists an ordering where $1 \ord 3$, while completeness on 134 requires an ordering where $3 \ord 1$. Therefore $(M, \bs)$ is not complete.
\end{ex}

\begin{prop}
    If $\chow(M, \bs)$ has a quadratic presentation, then $(M,\bs)$ is constructible. In particular, if $\chow(M, \bs)$ is Koszul then $(M,\bs)$ is constructible.
\end{prop}

\begin{proof}
    It is well-known that Koszul algebras are quadratic \cite{mm}. Assume for the sake of contradiction that $\chow(M, \bs)$ is quadratic, so the quotient ideal is generated by the linear and quadratic FY relations, and there exists some $G \in \bs$ which cannot be written as the join of two smaller building-set flats. Thus let $F_1, \dots, F_k$ be the maximal flats in $\bs$ below $G$. We have $F_i \meet F_j = \bot$, otherwise this would imply $F_i \join F_j \in \bs$, but $F_i \join F_j < G$ and this contradicts the maximality of the $F_i$. Therefore each atom is contained in exactly one of the $F_i$.

    Now consider the homomorphism on $\RR[x_F \colon F \in \bs]$ to $\RR[z]$ defined as
    \[
        x_G \mapsto z, \qquad x_{F_i} \mapsto -z, \qquad x_{F} \mapsto 0 \quad\text{otherwise}.
    \]
    For each atom $a$ contained in $G$, each of the relations $\sum_{G \geq a} x_G$ is 0, as $x_G$ contributes $z$ and one of the $x_{F_i}$ contributes $-z$. Also since each $F_i \leq G$ and each pair of $F_i, F_j$ are incomparable, all such pairs are nested and thus all the quadratic FY relations are 0.

    The quotient ideal of the Chow ring then maps entirely to 0, so this gives a surjection from $\chow(M, \bs)$ to $\RR[z]$. This implies that $\chow(M, \bs)$ is infinite-dimensional, a contradiction.
\end{proof}

On $\chow(M, \bs)$, the \textit{simplicial generators} are the elements
\[
    h_F = - \sum_{G \in \bs, G \geq F} x_G
\]
for all $F \in \bs$. Note that this is a triangular change of generators and thus invertible. Also $h_a = 0$ for all atoms $a$ by the FY relations. The simplicial presentation was developed for maximal building sets by Backman, Eur, and Simpson \cite{bes} and for arbitrary building sets on polymatroids by Pagaria and Pezzoli \cite{pp}.

\begin{prop}\label{prop:quadrel}
    For $G \in \bs$, if $G = F_1 \join F_2$ for $F_1, F_2 \in \bs$ strictly less than $G$ then
    \[
        (h_G - h_{F_1})(h_G - h_{F_2}) = 0.
    \]
    Thus if $(M, \bs)$ is constructible, taking a linear extension $G_1, \dots, G_N$ on $\bs$ of the inclusion order, then $h_{G_i}^2$ is contained in the ideal
    \[
        h_{G_i}^2 \in (h_{G_1}, \dots, h_{G_{i-1}})
    \]
    for all $1 \leq i \leq N$.
\end{prop}

\begin{proof}
    The first part of the proposition is a special case of \cite[Theorem 2.9]{pp}. We have
    \[
        h_G - h_{F_j} = \sum_{H \geq F_j, H \ngeq G} x_H,
    \]
    and for any term $x_{H_1} x_{H_2}$ in the product $(h_G - h_{F_1})(h_G - h_{F_2})$, let $X = H_1 \join H_2$ and note that $X \geq G$. This also implies that $H_1$ and $H_2$ are incomparable, otherwise the larger flat contains $G$. Both $H_1$ and $H_2$ are in the same factor of $\fac(H_1 \join H_2)$ as $G$. Therefore $X$ is a factor of itself and $X \in \bs$, so $x_{H_1} x_{H_2}$ is contained in the FY relations and the product is 0 as desired.

    Then $h_G^2 = h_G h_{F_1} + h_G h_{F_2} - h_{F_1} h_{F_2}$ which is contained in the desired ideal.
\end{proof}

\subsection{Decompositions of Lefschetz modules}

We follow the terminology of Amini, Huh, and Larson \cite{ahl}. Let $A$ be a finite-dimensional graded commutative $\RR$-algebra and let $\ka \subseteq A^1$ be a nonempty open convex cone.

\begin{defn}
    A Lefschetz module of degree $d$ over $(A,\ka)$ is a finite-dimensional graded $A$-module $V$ with an $A$-invariant symmetric bilinear form $Q$, satisfying the following conditions:
    \begin{enumerate}[label=(\roman*)]
        \item \textit{Poincar\'e duality}. $Q(V^i, V^j)=0$ unless $i + j = d$, and $Q \colon V^i \times V^{d-i} \to \RR$ is nondegenerate.
        \item \textit{Hard Lefschetz}. For every $\ell \in \ka$ and $i \leq d/2$, multiplication by $\ell^{d-2i}$ is an isomorphism
              \[
                  \ell^{d-2i} \colon V^i \to V^{d-i}.
              \]
        \item \textit{Hodge-Riemann relations}. For every $\ell \in \ka$ and $i \leq d/2$, the form
              \[
                  (u,v) \mapsto (-1)^i Q(u, \ell^{d-2i} v)
              \]
              is positive definite on
              \[
                  \ker \left( \ell^{d-2i+1} \colon V^i \to V^{d-i+1} \right).
              \]
    \end{enumerate}
\end{defn}
These properties are referred to as the K\"ahler package with respect to $\ka$. Pagaria and Pezzoli \cite[Theorem 4.7 and Theorem 4.21]{pp} prove that for an irreducible built matroid, $\chow(M,\bs)$ with $Q$ defined as the degree map satisfies the K\"ahler package with respect to the cone
\[
    \kbs = \left\{ \sum_{F \in \bs} d_F h_F \mid d_F > 0\right\}.
\]

We also make use of the Descent Lemma, following the formulation of \cite[Lemma 4.5]{ahl}. This result is proved by Cattani, Kaplan, and Schmid \cite{cks} and also by Kashiwara and Kawai \cite{kk}. See also \cite{cattani}.

\begin{lemma}[Descent Lemma]\label{lemma:descent}
    Let $(V,Q)$ be a Lefschetz module of degree $d$ over $(A, \ka)$ and let $x \in \overline\ka$. Then $V / \ker(x)$ equipped with the bilinear form $([u], [v]) \to Q(u, xv)$ is a Lefschetz module of degree $d - 1$ over $(A, \ka)$.
\end{lemma}

In the case that $x^2V = 0$, we can apply the Descent lemma to split the Hilbert series into terms corresponding to modules $V / \ker(x)$ and $\ker(x) / xV$.

\begin{lemma}\label{lemma:splitting}
    Let $(V, Q)$ be a Lefschetz module of degree $d$ over $(A, \ka)$ and let $x \in \overline{\ka}$ satisfy $x^2V = 0$. Define the graded $A$-modules $I$ and $K$ to be
    \[
        I = V / \ker(x), \qquad K = \ker(x) / xV
    \]
    with induced bilinear forms $Q_I(u,v) = Q(u, xv)$ and $Q_K(u,v) = Q(u,v)$, respectively. Then $I$ and $K$ are Lefschetz modules of degree $d - 1$ and $d$, respectively, over the same cone $\ka$. The Hilbert series of the modules satisfy
    \[
        \hilb(V) = (1+t)\hilb(I) + \hilb(K).
    \]
\end{lemma}

\begin{proof}
    The claim that $I$ is Lefschetz follows directly from \Cref{lemma:descent} on $x$. Since $x^2V = 0$, we have $xV \subseteq \ker(x)$. For any $u \in \ker(x)$ and $v \in V$,
    \[
        Q(u, xv) = Q(xu, v) = 0
    \]
    implies that $Q_K$ is well-defined on $K$. The nondegeneracy of $Q$ implies the set of vectors $v \in V$ such that $Q(v, \ker(x)) = 0$ has dimension $\dim V - \dim \ker(x) = \dim xV$, so the set of all such vectors is exactly $xV$ and $Q_K$ is nondegenerate. Thus Poincar\'e duality holds.

    For any $\ell \in \ka$ and $0 \leq i \leq d/2$, note that $I^j$ is isomorphic to $(xV)^{j+1}$ so hard Lefschetz on $I$ gives an isomorphism
    \[
        \ell^{d - 2i + 1} \colon (xV)^i \to (xV)^{d - i + 1}.
    \]
    Let $[v] \in K^i$ be the equivalence class of $v \in (\ker x)^i$ where $[v] \neq 0$ and $\ell^{d-2i+1}[v] = 0$. Then from the previous isomorphism, there exists some $w \in (xV)^i$ such that $\ell^{d-2i+1}(w) = \ell^{d-2i+1}(v)$. From construction, $[v - w] = [v]$ and $\ell^{d-2i+1}(v - w) = 0$. Thus the Hodge-Riemann relations on $V$ give
    \[
        (-1)^i Q_K ([v], \ell^{d-2i}[v]) = (-1)^i Q(v - w, \ell^{d-2i}(v - w)) > 0
    \]
    and the Hodge-Riemann relations are satisfied for $K$. Similarly, note that if $\ell^{d-2i}[v] = 0$ then Hodge-Riemann implies that $[v] = 0$. Thus $\ell^{d - 2i}$ is injective. By Poincar\'e duality, $\dim K^i = \dim K^{d-i}$ so it is an isomorphism as desired.

    It remains to prove the equation on the Hilbert series. Again using the isomorphism $I^i \to xV^i$, this implies that
    \[
        \dim V^i = \dim I^{i-1} + \dim K^i + \dim I^i.
    \]
    Multiplying by $t^i$ and summing over $i$ yields
    \[
        \hilb(V) = (1+t) \hilb(I) + \hilb(K).
    \]
\end{proof}

The fact that $K$ is a Lefschetz module also follows from \cite[Section 4.3]{ahl}, identifying $K$ with $\operatorname{Prim}_x^{\bullet, [0]}$, which is Lefschetz by \cite[Corollary 1.11]{ahl} taking $k = 0$.

\gammapositive*

\begin{proof}
    It suffices to prove the theorem for irreducible built matroids, since the Chow ring of a reducible built matroid can be written as the tensor product of Chow rings of irreducible built matroids. For $A = \chow(M, \bs)$, write the simplicial generators as $h_i = h_{G_i}$ according to the notation of \Cref{prop:quadrel}. As previously mentioned, this satisfies the K\"ahler package with respect to
    \[
        \kbs = \left\{ \sum_{F \in \bs} d_F h_F \mid d_F > 0\right\}.
    \]
    Note that each $h_i$ is contained in the closure of $\kbs$. We prove $\gamma$-positivity for Hilbert series of all Lefschetz $A$-modules over the cone $\kbs$. Given such a module $V$ of degree $d$, let $k$ be the largest index such that for all $i \leq k$, $h_i$ annihilates $V$. We induct backwards on $k$. If $k = N$ then all $x \in \kbs$ act as the zero map on $V$. By hard Lefschetz on any such $x$, $x^{d - 2i}$ is an isomorphism on $V^i \to V^{d-i}$ for all $i \le d/2$, so $\dim V^i = 0$ unless $d$ is even and $i = d/2$. Thus $\hilb(V) = 0$ if $d$ is odd and $\hilb(V) = \dim(V^{d/2}) t^{d/2}$ if $d$ is even, so $\hilb(V)$ is $\gamma$-positive.

    Otherwise if $k < N$, \Cref{prop:quadrel} implies that $h_{k+1}^2V = 0$. Then \Cref{lemma:splitting} on $h_{k+1}$ yields two Lefschetz modules $I$ and $K$. It follows from the constructions of $I$ and $K$ that $h_1, \dots, h_{k+1}$ also annihilate these modules. Thus both modules satisfy the inductive claim for larger values of $k$ and their Hilbert series are $\gamma$-positive. From the lemma,
    \[
        \hilb(V) = (1+t) \hilb(I) + \hilb(K)
    \]
    where $I$ and $K$ have degree $d - 1$ and $d$, respectively, so the coefficients of the $\gamma$-expansion sum and $V$ is $\gamma$-positive as desired. We conclude by taking $V = \chow(M, \bs)$.
\end{proof}

On a Chow ring $\chow(M,\bs)$ and a flat $F \in \bs$ with $\rk(F) = 2$, we have $h_F^2 = 0$. Pagaria and Pezzoli prove the following isomorphism \cite[Lemma 4.11]{pp}
\[
    \chow(M,\bs) / \ker(h_F) \cong \chow(\tr_F M, \tr_F \bs)
\]
to the Chow ring of the principal truncation at $F$. Note that $\chow(M,\bs) / \ker(h_F)$ is precisely the module $I$ in \Cref{lemma:splitting}.

\fvector*

\begin{proof}
    Again write the simplicial generators of $\chow(M, \bs)$ as $h_i = h_{G_i}$ according to the notation of \Cref{prop:quadrel}, $\chow(M, \bs) = \RR[h_1, \dots, h_N] / J$ for some homogeneous ideal $J$. Consider the standard monomials according to the lexicographic order $h_1 < \dots < h_N$. For all atoms $a$, $h_a = 0$ and from \Cref{prop:quadrel}, $J$ contains quadratic relations with leading monomial $h_i^2$ for all non-atomic $G_i$. Thus $\operatorname{in}(J)$ contains all squares $h_i^2$, so the standard monomials are squarefree. They are also closed under taking subsets, so the standard monomials form a simplicial complex.

    For (2), choose any $\ell\in\kbs$. By hard Lefschetz, multiplication by $\ell$ is injective from $\chow(M,\bs)^{i-1}$ to $\chow(M,\bs)^i$ for $i\leq\lfloor d/2\rfloor$, so
    \[
        \dim(\chow/(\ell))^i =
        \begin{cases}
            h_i-h_{i-1}, & i\leq\lfloor d/2\rfloor, \\
            0,           & i>\lfloor d/2\rfloor,
        \end{cases}
    \]
    where $h_{-1}=0$. The defining ideal of this algebra still contains all the $h_i^2$ in its initial ideal, so the previous argument also applies to $\chow/(\ell)$.
\end{proof}

Note that the proof of \Cref{thm:f-vector} only requires the relations of \Cref{prop:quadrel} and the hard Lefschetz property.

\section{A Formula for the Chow Polynomial}

Coron, Ferroni, and Li present a combinatorial formula for the Chow polynomial of complete built matroids, also implying $\gamma$-positivity \cite[Section 5.2]{cfl2}. In this section, we extend their formula to arbitrary building sets and prove the following formula for the Chow polynomial:

\chowformula*

We follow the notation of \cite{cfl2} throughout this section. We introduce the notion of descents on maximal nested sets, as defined by Coron, Ferroni, and Li \cite{cfl1}. Consider a built matroid $(M, \bs)$ with ground set $E$, and fix a total ordering on the atoms $\ord$ and a maximal nested set $\nested \in \cN(M, \bs)$. Then all the local intervals of $\nested$ have rank 1 and we can define the labels
\[
    \lambda_\nested(G) = \min_{\ord} \{ e \in E \colon J^G \join e = G \}.
\]
for all $G \in \nested$. By \Cref{lemma:tree}, if $G \in \nested$ is not a maximal element then it has a unique parent $p(G)$ defined to be the unique minimal flat in $\nested$ larger than $G$.

We say that $G \in \nested$ is a descent of $\nested$ if $\lambda_\nested(p(G)) \ord \lambda_\nested(G)$, and we denote the set of descents as $\des(\nested) \subseteq \nested$. If $G \in \min \nested$, we also say $G$ is a bottom descent, and if $G$ and all its children are descents, then $G$ is a double descent. A maximal nested set $\nested$ is stable if it has no bottom descents nor double descents. Note that if $\nested$ is stable, then the local intervals of $\des(\nested)$ have rank at least 2. Let $\cN^{\text{stable}}(M, \bs)$ be the set of stable maximal nested sets on $(M, \bs)$.

Consider a built matroid $(M, \bs)$ and total order $\ord$ on the ground set $E = \{ e_1 \ord e_2 \ord \dots \ord e_k \}$. Define the flats $X_i = e_1 \join \dots \join e_i$ and $X_0 = \bot$, and for $X_{i-1} < X_i$, let the flat $C_i = X_i / X_{i-1}$ be the unique factor of $X_i$ not in $X_{i-1}$. Note that $e_i \in C_i$. We define the $\ord$-chain $C_\ord$ as
\[
    C_\ord = \{C_i \colon X_{i-1} < X_i\}.
\]

\begin{prop}
    $C_\ord$ is the unique maximal nested set on $(M, \bs)$ with no descents.
\end{prop}

\begin{proof}
    By construction, $C_\ord$ is contained in the building set $\bs$. To prove nestedness, consider any antichain $\{C_{i_1}, \dots, C_{i_k}\}$ where $i_1 < i_2 < \dots < i_k$ such that $G = C_{i_1} \join \dots \join C_{i_k}$ is in the building set. Since each $C_{i_j} \leq X_{i_j} \leq X_{i_k}$, we have $C_{i_k} \leq G \leq X_{i_k}$. We must also have $G = C_{i_k}$, so $C_{i_j} \leq C_{i_k}$. Thus the antichain only contains $C_{i_k}$, and $C_\ord$ is nested.

    Observe that each $C_i$ satisfies $C_i \leq X_i$ and $C_i \nleq X_{i-1}$, so each $C_i$ is unique. Then $X_i = X_{i-1} \join e_i$ so $\rk X_i - \rk X_{i-1} \leq 1$ and $X_k = \top$ so there are $(\rk M)$ distinct flats in $C_\ord$. Thus $\abs{C_\ord} = \rk M$, and \Cref{lemma:maximal-nested-1} implies that $C_\ord$ is therefore a maximal nested set. This also implies that all the local intervals in $C_\ord$ have rank 1.

    For any $C_i$, note that $C_j < C_i$ implies that $j < i$. We have $C_1 \join \dots \join C_i = X_i$, and $[0, X_i] \cong \prod_{G \in \fac X_i} [0, G]$ where $C_i$ is a factor of $X_i$. Let $F_i$ be the coordinate of $[0,C_i]$ in the structural isomorphism. Any $C_j$ only contributes to $F_i$ in the isomorphism if $C_j < C_i$, so $J^{C_i} = \bigvee_{C_j < C_i} C_j = F_i$, and thus $J^{C_i} = X_{i-1} \meet C_i$. Since $X_{i-1} \join e_i = X_i$, this implies $J^{C_i} \join e_i = C_i$, and for any $j < i$, if $e_j \in C_i$ then $e_j \in X_{i-1} \meet C_i = J^{C_i}$. Thus $\lambda_{C_\ord}(C_i) = e_i$, and $C_\ord$ has no descents.

    Conversely, let $\mathcal{T}$ be a descent-free maximal nested set, and order its flats $G_1, \dots, G_N$ by increasing labels. In this order, if $G_i < G_j$ then $i < j$. Define $Y_j = \bigvee_{i \leq j} G_i$, and by \Cref{lemma:tree}, the maximal elements of $\{G_1, \dots, G_j\}$ are exactly $\fac(Y_j)$. Since $G_j$ is maximal, it must be a factor of $Y_j$. Under the structural isomorphism at $Y_j$, the coordinate of $Y_{j-1}$ in $G_j$ is $J_{\mathcal{T}}(G_j)$. Thus the $Y_j$ form a chain with increasing labels. This uniquely determines the $Y_j$ and yields $G_j$ as the unique factor of $Y_j$ not in $Y_{j-1}$.
\end{proof}

For any flats $F \in \lat(M) ,G \in \bs$, define $C_\ord(F, G)$ to be $C_\ord$ on $[F,G]$ with building set $\bs_F^G$. We now define the completion of an arbitrary nested set as follows.

\begin{defn}
    For a nested set $\nested$, define the completion $\comp{\nested}$ to be
    \[
        \comp{\nested} = \nested \circ (C_\ord(J^G, G))_{G \in \nested \cup \top}.
    \]
\end{defn}

This directly generalizes the completion map of Coron, Ferroni, and Li \cite[Definition 5.12]{cfl2}. By \Cref{prop:nested-construction} and \Cref{lemma:maximal-nested-1}, $\comp{\nested}$ is necessarily maximal. Additionally, the following lemma implies that the completion will not create new descents:

\begin{lemma}[{\cite[Lemma 2.24]{cfl1}}]\label{lemma:labelcomp}
    Let $\nested\circ(\nested_G)_G$ be a composition of nested sets as above. If $G'\in\nested_G$ has a rank-one local interval in $\nested_G$, then
    \[
        \lambda_{\nested_G}(G')
        =\lambda_{\nested\circ(\nested_G)_G}(G'/J^G).
    \]
\end{lemma}

Thus for any flat $F \in \comp\nested \setminus \nested$, $F$ corresponds to some $G'$ in $C_\ord(J^G, G)$. This has no descents in $L^G(\nested)$, so \Cref{lemma:labelcomp} implies $F$ is not a descent and $\des(\comp\nested) \subseteq \nested$ for all $\nested \in \cN(M,\bs)$.

\begin{prop}\label{prop:compcontain}
    Let $\TT$ be a stable maximal nested set. Then for any nested set $\nested$,
    \[
        \comp\nested = \TT \iff \des(\TT) \subseteq\nested\subseteq \TT.
    \]
\end{prop}

\begin{proof}
    If $\comp\nested = \TT$ then $\nested \subseteq \TT$ and the containment $\des(\TT) \subseteq \nested$ is implied by \Cref{lemma:labelcomp}. Conversely, if $\des(\TT) \subseteq\nested\subseteq \TT$ then the flats in $\TT \setminus \nested$ correspond to maximal nested sets in the local intervals of $\nested$. \Cref{lemma:labelcomp} implies that these nested sets do not have any descents so by uniqueness, we obtain $\comp\nested = \TT$.
\end{proof}

Finally, consider the map $\Psi \colon \fy(M, \bs) \to \cN^{\text{stable}}(M, \bs)$ defined as
\[
    \Psi(x_{\nested}^{\alpha_{\nested}}) = \comp\nested.
\]
For each monomial $x_\nested^{\alpha_\nested}$, we must have $\alpha_\nested \geq 1$ so the local interval at each $G \in \nested$ must have rank at least 2. Then $\comp\nested$ cannot have a double descent or a bottom descent, since that implies a rank 1 local interval in $\nested$. Given any stable maximal nested set $\TT$, the previous proposition also implies that $\comp{(\des(\TT))} = \TT$. Thus the image of the map $\Psi$ is exactly $\cN^{\text{stable}}(M,\bs)$.

Write $[m] = 1 + t + t^2 + \dots + t^{m-1}$ for $m \geq 1$ and $[0] = 0$. Fixing a stable maximal nested set $\TT$, for a flat $F \in \TT$ let $c_\TT(F)$ be the number of children of $F$ which are not descents, and let $n_\TT(F) = c_\TT(F) + \mathbf{1}_{F \notin \des(\TT)}$. Since there are no double descents or bottom descents, each $n_\TT(F) \geq 1$. The fibers of $\Psi$ partition the FY-monomials in the following way:

\begin{thm}\label{thm:fiberformula}
    For any stable maximal nested set $\TT$ in $(M, \bs)$,
    \[
        \sum_{m \in \Psi^{-1}(\TT)} t^{\deg(m)} = t^{\abs{\des(\TT)}} \prod_{F \in \TT} [n_\TT(F)].
    \]
    Summing over all stable maximal nested sets gives the formula of \Cref{thm:chowformula}.
\end{thm}

\begin{proof}
    It suffices to prove this formula for irreducible building sets. Consider a stable maximal nested set $\TT$ which necessarily contains $\top$. By \Cref{prop:compcontain}, a monomial $x_\nested^\alpha$ is contained in the support $\Psi^{-1}(\TT)$ if and only if $\des(\TT) \subseteq \nested \subseteq \TT$. For each flat $F \in \TT$, consider the subsets $\TT_F = \{ G \in \TT \colon G \leq F\}$ and let $\mathcal D_F = \TT_F \cap \des(\TT)$. Define the polynomials
    \[
        P_F = \sum_{\nested, \alpha_G} t^{\sum_{G\in \nested} \alpha_G}, \qquad Q_F = \sum_{\nested, \alpha_G} t^{(\sum_{G \in \nested} \alpha_G) +\rk(F) - \rk (\bigvee_{G\in \nested} G)}.
    \]
    where the sum is taken over all $\nested, \alpha_G$ such that $\mathcal D_F \subseteq \nested \subseteq \TT_F$ and $1 \leq \alpha_G < \rk(G) - \rk(J^G)$. That is, $P_F$ counts the FY monomials with support $\mathcal{D}_F \subseteq \nested \subseteq \TT_F$. We show by induction that
    \[
        P_F = t^{\abs{\mathcal D_F}} \prod_{G \in \TT_F}[n_\TT(G)], \qquad Q_F = t^{\mathbf{1}_{\{F \notin \mathcal{D}_F\}}} P_F.
    \]
    For all leaves $F$, note that $F \notin \des(\TT)$, $P_F = 1$, and $Q_F = t$. For any other $F$, label its children $F_1, \dots, F_k$. Choose a monomial $x_{\nested_i}^{\alpha_i}$ counted by each $P_{F_i}$,
    with support $\mathcal{D}_{F_i} \subseteq \nested_i \subseteq \TT_{F_i}$. Define
    \[
        W = t^{\sum_{i=1}^k\sum_{G\in\nested_i}\alpha_G}, \qquad
        U = \sum_{i=1}^k \left(\rk(F_i) -\rk\left(\bigvee_{G\in\nested_i}G\right)\right).
    \]
    Since $\TT$ is a maximal nested set, each local interval has rank 1 and thus we have
    \[
        \rk(F) - \rk\left(\bigvee_{G \in \nested_i, 1 \leq i \leq k} G\right) = U + 1.
    \]
    Thus the FY monomials of the form $x_F^j \prod_{i = 1}^k x_{\nested_i}^{\alpha_i}$ for $j \geq 1$ contribute $t W [U]$ to both $P_F$ and $Q_F$. If $F \notin \des(\TT)$, the FY monomial $\prod_{i = 1}^k x_{\nested_i}^{\alpha_i}$ contributes $W$ to $P_F$ and $t^{U+1} W$ to $Q_F$.

    Summing $W$ and $t^U W$, respectively, over all possible contributions gives $\sum W = \prod_{i=1}^k P_{F_i}$ and
    \[
        \sum t^U W = \prod_{i=1}^k Q_{F_i}= t^{c_\TT(F)} \prod_{i=1}^k P_{F_i}.
    \]
    If $F \in \des(\TT)$, we obtain
    \[
        P_F = Q_F = \sum tW [U] = \frac{t}{1 - t} (\prod_{i=1}^k P_{F_i} - \prod_{i=1}^k Q_{F_i}) = t [c_\TT(F)] \prod_{i=1}^k P_{F_i}.
    \]
    If $F \notin \des(\TT)$, we have $Q_F = t P_F$ and
    \[
        P_F = \sum W \cdot [U+1] = [c_\TT(F) + 1] \prod_{i = 1}^k P_{F_i}.
    \]
    Thus the induction works, and
    \[
        \sum_{m\in\Psi^{-1}(\TT)}
        t^{\deg(m)}
        =
        P_{\top}
        =
        t^{\abs{\des(\TT)}}
        \prod_{F\in\TT}[n_\TT(F)]
    \]
    as desired. Summing over all stable maximal nested sets $\TT$ gives the formula for the Chow polynomial.
\end{proof}

\begin{ex}
    Consider the built matroid on $U_{4,5}$ of \Cref{ex:constructible} with the lexicographic order on the atoms. The building set $\bs$ contains the atoms and the flats
    \[
        12, \quad 34, \quad 123, \quad 134, \quad E.
    \]
    The descentless maximal nested set is the chain $\{1, 12, 123, E\}$, which contributes $[2]^3 = 1 + 3t + 3t^2 + t^3$ to the Chow polynomial. This includes the FY monomials $1$ and $x_{E}^3$. The chain $\{3, 34, 134, E\}$ has labels $3, 4, 1, 2$ respectively, so it has a descent at $34$ and it is stable. This contributes $t[2] = t + t^2$ to the Chow polynomial, corresponding to FY monomials $x_{34}$ and $x_{34} x_E$. The nested set $\{1, 3, 134, E\}$ has labels $1, 3, 4, 2$ respectively, so it has a descent at $134$ and it is stable. This set contributes $t[2] = t+t^2$ to the Chow polynomial, corresponding to FY monomials $x_{134}$ and $x_{134}^2$. Thus the Chow polynomial is
    \[
        \hilb(M, \bs) = 1 + 5t + 5t^2 + t^3 = (1 + t)^3 + 2t(1+t).
    \]
\end{ex}

For a given stable maximal nested set $\TT$, let $c$ be the number of maximal elements of $\TT$. No maximal elements are a descent, and every other non-descent occurs exactly once as a non-descent child. Therefore
\[
    \sum_{F\in\TT}c_\TT(F)=\abs{\TT}-\abs{\des(\TT)}-c
\]
The top degree of the Chow ring is $d=\rk(M)-c$, and hence
\[
    \sum_{F\in\TT}(n_\TT(F)-1)=d-2 \abs{\des(\TT)}.
\]
Each $[n_\TT(F)]$ is palindromic and unimodal of degree $n_\TT(F)-1$, so each term in the sum of \Cref{thm:chowformula} is also palindromic and unimodal about degree $d/2$. This provides a combinatorial proof that the Chow polynomial of a built matroid is palindromic and unimodal. Angarone, Nathanson, and Reiner provide another argument by decomposing the FY monomials into symmetric chains \cite{anr}.

On a complete built matroid $(M, \bs)$, consider any $\TT \in \cN^{\text{stable}}(M, \bs)$ and work with the order on the atoms giving completeness. In the proof of \Cref{thm:fiberformula}, for any $F \in \TT$, we have $c_\TT(F) \leq 1$ since the non-descent children of $F$ form a chain in the local intervals of $\des(\TT)$. Thus each $n_\TT(F) \leq 2$, and each stable maximal nested set contributes 1 to the gamma coefficient $\gamma_i$ corresponding to the number of descents. This gives the formula of \cite[Theorem 5.13]{cfl2}.

\section*{AI Disclosure}

LLM assistance was used in developing the proof of \Cref{thm:gamma-positive}, particularly in working with the Hodge-theoretic arguments.

\bibliographystyle{amsalpha}
\bibliography{references}

\end{document}